\documentclass[11pt,a4paper]{amsart}
\usepackage[T1]{fontenc}
\usepackage{lmodern,amssymb,mathrsfs}
\usepackage[expansion=false]{microtype}
\usepackage[hmargin=26mm,vmargin=24mm]{geometry}
\usepackage{tikz}
\usepackage[hidelinks]{hyperref}
\ifdefined\pdfglyphtounicode\pdfglyphtounicode{Eth}{0110}\fi
\hypersetup{pdftitle={Equivariant bordism of closed connected (k+1)-manifolds with effective (Z/2)\string^k-actions},
  pdfauthor={Hao Li and Bo Chen}}
\numberwithin{equation}{section}
\makeatletter
\renewcommand{\section}{\@startsection{section}{1}%
  \z@{1.25\linespacing\@plus.4\linespacing\@minus.2\linespacing}%
  {.6\linespacing}{\normalfont\scshape\centering}}
\makeatother
\newtheorem{maintheorem}{Theorem}

\newtheorem{theorem}{Theorem}[section]
\newcommand{\Z}{\mathbb Z_2}
\newcommand{\R}{\mathbb R}
\newcommand{\E}{\mathcal E}
\newcommand{\N}{\mathfrak N}
\newcommand{\D}{\mathscr D}
\newcommand{\Pt}{\mathcal P(G_k)}
\newcommand{\Cir}{\mathcal L(G_k)}
\DeclareMathOperator{\Hom}{Hom}

\title[Equivariant bordism of $(k+1)$-manifolds with $(\Z)^k$-actions]{Equivariant bordism of closed connected\\ $(k+1)$-manifolds with effective $(\Z)^k$-actions}
\author{Hao Li}
\address{College of Mathematics and Sciences, Shanghai Normal University, Shanghai 200234, China}
\email{14110840001@fudan.edu.cn}
\thanks{Hao Li was partially supported by the National Natural Science Foundation of China (Grant No.~12501087) and the Shanghai Magnolia Talent Program Pujiang Project.}
\author{Bo Chen}
\address{School of Mathematics and Statistics, \newline Huazhong University of Science and Technology, Wuhan, China}
\email{bobchen@hust.edu.cn}
\thanks{Bo Chen was supported by the National Natural Science Foundation of China (Grant No.~W2621002).}

\newtheorem{proposition}[theorem]{Proposition}
\newtheorem{lemma}[theorem]{Lemma}
\newtheorem{corollary}[theorem]{Corollary}
\theoremstyle{remark}
\newtheorem{remark}{Remark}[section]

\theoremstyle{plain}
\newcommand{\X}{X(G_k)}
\newcommand{\Aut}{\operatorname{Aut}(G_k)}
\newcommand{\LK}{\operatorname{Lk}_{\X}}
\newcommand{\EC}{\mathfrak B^{\circ}}
\newcommand{\res}{\operatorname{Res}^{G_{k+1}}_{G_k}}
\newcommand{\Hred}{\widetilde H}
\newcommand{\Cred}{\widetilde C}
\newcommand{\Dp}{D_{\mathrm{pt}}}
\newcommand{\Dc}{D_{\mathrm{cir}}}
\newcommand{\bd}{\partial_{\mathrm{CLL}}}
\begin{document}
\begin{abstract}
For $G_k=(\Z)^k$, we compute the geometric unoriented equivariant bordism group $\E_{k+1}(G_k)$ generated by closed connected effective $G_k$-manifolds of dimension $k+1$.
We establish a necessary and sufficient criterion for the realizability of faithful fixed normal data.
We identify $\E_{k+1}(G_k)$ with the top homology of an extended dual complex and derive a closed dimension formula.
We construct a geometric basis of $\E_{k+1}(G_k)$ represented by restrictions of maximal-rank generalized real Bott actions.
\end{abstract}
\maketitle
\raggedbottom
\section{Introduction}
\begingroup
Let $G_k=(\Z)^k$, $k\ge1$. We study smooth $G_k$-actions that preserve each connected component and act effectively on it. The classes of such \emph{component-wise effective} actions on closed $n$-manifolds form a subspace $\E_n(G_k)\subseteq\N_n^{G_k}$ of the geometric unoriented equivariant bordism ring $\N_*^{G_k}$. We compute $\E_{k+1}(G_k)$, whose classes have connected representatives (Remark~\ref{rem:connected}).

For involutions, Conner and Floyd~\cite[Theorem~28.1]{CF} computed $\N_n^{G_1}$ and Alexander~\cite{Alexander} determined the ring structure. For general $k$, Hausmann and Schwede~\cite{HS} gave a universal characterization of bordism for commuting involutions. Firsching's pullback description~\cite{Firsching} relates $\N_*^{G_k}$ to tom Dieck's homotopical equivariant bordism~\cite{tomDieck1970} and to fixed normal data.

For a closed $G_k$-manifold $M^n$, the fixed set $M^{G_k}$ and its equivariant normal bundle determine $[M]\in\N_n^{G_k}$~\cite{Stong1970,tomDieck}, a principle going back to Conner and Floyd~\cite[Section~28]{CF}. Thus the union of components disjoint from $M^{G_k}$ is nullbordant. Each component meeting $M^{G_k}$ is invariant. Grouping these components according to the kernel $J$ of the restricted action gives the additive decomposition~\eqref{equation:2.3}
\[
 \N_n^{G_k}\cong\bigoplus_{J\le G_k}\E_n(G_k/J).
\]
Here $J=G_k$ gives ordinary bordism $\N_n$, while $J=0$ gives $\E_n(G_k)$.

For a component-wise effective action, the normal weights along each fixed component span $G_k^*=\Hom(G_k,\Z)$ by Bochner's theorem~\cite{Bochner}. Hence each fixed component has codimension at least $k$. If $n<k$, the fixed set is empty and $\E_n(G_k)=0$.

Write $\E_n^0(G_k)\subseteq\E_n(G_k)$ for the classes admitting a representative with only isolated fixed points. In dimension $k$ we have $\E_k(G_k)=\E_k^0(G_k)$. At each fixed point the tangent weights form a basis of $G_k^*$. Its dual is a maximal simplex of $\X$, the complex of linearly independent subsets of $G_k$. Using Lü and Tan's duality~\cite{LT}, Chen, Lü and Tan~\cite{CLT} identified $\E_k(G_k)$ with $\Hred_{k-1}(\X;\Z)$. Small covers over products of simplices generate $\E_k(G_k)$~\cite{CLT,LT}.

In dimension $k+1$, Chen, Li and Lü~\cite{CLL} studied $\E_{k+1}^0(G_k)$. To compute $\E_{k+1}(G_k)$ we must also allow fixed circles. The normal bundle of each circle splits into $k$ real line bundles, trivial or Möbius, whose weights again form a basis of $G_k^*$.

\emph{Given finitely many circles with prescribed equivariant normal bundles of this form, can we always add isolated points with suitable tangent representations so that the resulting data are realized by an effective $G_k$-action on a closed connected $(k+1)$-manifold? If so, which collections of tangent representations can occur at these points?}

Both questions concern the image of the fixed normal data map $\Phi_{k+1}$. At each isolated point $x$, the $k+1$ tangent weights must be nonzero and span $G_k^*$. Write $\tau_x$ for their formal product. Such monomials form a basis of the $\Z$-vector space $\Pt$. The \emph{point datum} is $p=\sum_x\tau_x$.

For each unordered basis $B$ of $G_k^*$, consider the prescribed circles with normal weights $B$. For each $\rho\in B$, count modulo two those circles whose weight-$\rho$ normal line is Möbius. These counts are the coordinates $\rho(\ell_B)$ of a vector $\ell_B\in G_k$ in the dual basis $B^\vee$. The \emph{circle datum} is $\ell=(\ell_B)_B\in\Cir=\bigoplus_B G_k$.

Applying these definitions to $M^{G_k}$ gives the injection (Theorem~\ref{th:detect})
\[
\Phi_{k+1}:\E_{k+1}(G_k)\hookrightarrow\Pt\oplus\Cir,\qquad [M]\longmapsto(p(M),\ell(M)).
\]
The pair $(p,\ell)$ determines the bordism class of the fixed normal data (Section~\ref{sec:coords}). If $(p,\ell)$ lies in the image, Lemma~\ref{lem:replace-fixed} and Remark~\ref{rem:connected} give a connected realization of the prescribed points and circles with their given normal bundles.

The first question asks whether $\operatorname{Im}\Phi_{k+1}$ projects onto $\Cir$. The answer is yes. For each $B$ and $\rho\in B$, we construct an effective $G_k$-action on a projective plane bundle $Q_{B,\rho}$ (Section~\ref{sec:circle-bundles}). Its unique fixed circle has normal weights $B$, and only the weight-$\rho$ line is Möbius. For any $\ell\in\Cir$, the disjoint union $Q_\ell$ of the $Q_{B,\rho}$ with $\rho(\ell_B)=1$ therefore satisfies
\[
 \Phi_{k+1}[Q_\ell]=(p(Q_\ell),\ell).
\]

The second question asks which point data $p$ can occur for a given circle datum $\ell$. Adding $\Phi_{k+1}[Q_\ell]$ to $(p,\ell)$ gives $(p+p(Q_\ell),0)$. Since fixed circles with zero total datum can be removed by bordism, $(p,\ell)$ is realizable exactly when $p+p(Q_\ell)$ is realizable with only isolated fixed points (Proposition~\ref{prop:reduction}).\footnote{Li, Chen, Lü and Shen~\cite{LCLS} gave an evenness criterion for actions with only isolated fixed points. For the classical integrality criterion see~\cite{tomDieck,KS} and~\cite[Theorem~1.1]{LCLS}. For further results see~\cite{Lu3,LuFew,LuGraphs,GLfive,CLY,GLring}. Pergher~\cite{PergherPoint} studied actions fixing a point and a connected positive-dimensional manifold.}

Chen, Li and Lü~\cite{CLL} use the unique nonzero relation among the weights of each monomial $\tau$ to define a chain $\Dp(\tau)$ (Section~\ref{sec:duality}). The linear extension $\Dp$ identifies $\Pt$ with the top chain group of $(\mathfrak B_\bullet(G_k),\bd)$. By their criterion~\cite[Theorem~4.7]{CLL}, $p$ is realizable with only isolated fixed points if and only if $\bd\Dp(p)=0$. Applying this criterion to $p+p(Q_\ell)$ gives
\[
 (p,\ell)\in\operatorname{Im}\Phi_{k+1}
 \quad\Longleftrightarrow\quad
 \bd\Dp(p)=\bd\Dp\bigl(p(Q_\ell)\bigr).
\]

The boundary on the right can be computed directly from $\ell$. The dual bases $B^\vee$ are precisely the $(k-1)$-simplices of $\X$, so $\ell$ defines a $G_k$-valued simplicial chain
\[
 \Dc(\ell)=\sum_B\ell_B\otimes[B^\vee]\in G_k\otimes\Cred_{k-1}(\X).
\]
With $d^X$ denoting the augmented simplicial boundary, Lemma~\ref{lem:point-correction} gives
\[
 \bd\Dp\bigl(p(Q_\ell)\bigr)=(\mathrm{id}_{G_k}\otimes d^X)\Dc(\ell).
\]
To include the circle contribution, we adjoin $G_k\otimes\Cred_{k-1}(\X)$ to $\mathfrak B_\bullet(G_k)$ in degree $k-2$ and extend $\bd$ by $\mathrm{id}_{G_k}\otimes d^X$ on this summand. In the resulting complex $(\EC_\bullet(G_k),\partial)$, the top chain $D(p,\ell)=\Dp(p)+\Dc(\ell)$ satisfies
\[
 \partial_{k-2}D(p,\ell)=\bd\Dp(p)+(\mathrm{id}_{G_k}\otimes d^X)\Dc(\ell)
 =\bd\Dp\bigl(p+p(Q_\ell)\bigr).
\]
\begin{maintheorem}[Geometric realization]\label{th:A}
For every $(p,\ell)\in\Pt\oplus\Cir$,
\[
 (p,\ell)\in\operatorname{Im}\Phi_{k+1}
 \quad\Longleftrightarrow\quad
 \partial_{k-2}D(p,\ell)=0.
\]
Equivalently, $(p,\ell)$ is realizable if and only if
\[
 \sum_{\tau\in\operatorname{supp}p}\bd\Dp(\tau)
 =\sum_B\sum_{a\in B^\vee}\ell_B\otimes[B^\vee\setminus\{a\}],
\]
where each term on the left is given by~\eqref{eq:point-term} and~\eqref{eq:repeated}.

Let $Y$ be any finite disjoint union of points and circles with trivial $G_k$-action. Let $\nu$ be a real $G_k$-vector bundle over $Y$ of rank $k+1$ at the isolated points and $k$ along the circles. Suppose each fiber representation is faithful and has no trivial summand. If the data $(p,\ell)$ of $(Y,\nu)$ satisfy the criterion above, there is a smooth effective $G_k$-action on a closed connected $(k+1)$-manifold $M$ with $M^{G_k}=Y$ and $\nu_{Y\subset M}\cong_{G_k}\nu$.
\end{maintheorem}
By Theorem~\ref{th:A} with $p=0$, the circles alone are realizable exactly when $\Dc(\ell)$ is a cycle. Otherwise every realization has an isolated fixed point with a repeated tangent weight by~\eqref{eq:repeated}.

Since $D$ maps $\Pt\oplus\Cir$ isomorphically onto the top chain group, Theorem~\ref{th:A} gives the $\Aut$-equivariant isomorphism (Corollary~\ref{cor:top-homology})
\[
 \E_{k+1}(G_k)\xrightarrow[\cong]{\ D\circ\Phi_{k+1}\ } H_{k-2}(\EC_\bullet(G_k)).
\]

We compute this homology using the column spectral sequence. In the double complex of Chen, Li and Lü~\cite{CLL}, adjoining the circle summand in bidegree $(-1,k-1)$ completes column $-1$ and gives $\EC_\bullet(G_k)$ as the total complex. The chain $\Dp(\tau)$ lies in column $j$ if the unique nonzero relation among the weights of $\tau$ has \emph{length} $j+2$, counting weights with multiplicity.

The vertical homology $E^1_{j,q}$ vanishes unless $j+q=k-2$ (Proposition~\ref{prop:column-homology}). Column $-1$ gives $k$ copies of $\Hred_{k-1}(\X)$. For $j\ge0$, each class of $j$-simplices under the exchanges in Section~\ref{sec:duality} contributes the top reduced homology of their common link. The classes have size $1$ for $j=0$ and $j+2$ for $j\ge1$~\cite[Proposition~3.2]{CLL}.

Let $f_{j,k}$ count the $j$-simplices of $\X$ and $A_{j,k}$ be the top reduced Betti number of the link of any such simplex. Here $\LK(\emptyset)=\X$ and $f_{-1,k}=A_{k-1,k}=1$.
\begin{maintheorem}[Dimension formula]\label{th:B}
The column spectral sequence collapses at $E^1$, and
\[
 \dim_{\Z}\E_{k+1}(G_k)=kA_{-1,k}+A_{0,k}f_{0,k}+\sum_{j=1}^{k-1}\frac{A_{j,k}f_{j,k}}{j+2}.
\]
\end{maintheorem}
The section $\ell\mapsto[Q_\ell]$ of the circle projection gives $\E_{k+1}(G_k)\cong\E_{k+1}^0(G_k)\oplus\Cir$ by~\eqref{equation:3.22}. For $k\ge2$, subtracting $\dim\Cir=kf_{k-1,k}$ from the dimension in Theorem~\ref{th:B} recovers the formula of Chen, Li and Lü~\cite[Theorem~1.2]{CLL} for $\E_{k+1}^0(G_k)$.

By~\eqref{eq:column-quotient}, the groups $E^1_{j,k-j-2}$ are the successive quotients of the column filtration on $\E_{k+1}(G_k)$. To lift their bases, we first write Björner's link cycles as sums over vertices of products of simplices (Lemma~\ref{lem:link-product}). We then add simplex factors and choose facet colors to construct generalized real Bott manifolds. Restricting their standard $G_{k+1}$-actions to $G_k$ realizes each required cycle in column $j$ with higher columns zero.
\begin{maintheorem}[Geometric basis]\label{th:C}
The group $\E_{k+1}(G_k)$ has a basis represented by restrictions of standard $G_{k+1}$-actions on $(k+1)$-dimensional generalized real Bott manifolds. For each $-1\le j\le k-1$, the basis elements $[M]$ for which $D(\Phi_{k+1}[M])$ has last nonzero column $j$ give a basis of $E^1_{j,k-j-2}$ by projection to that column.

In particular, for the standard inclusion $G_k\hookrightarrow G_{k+1}$, the restriction map
\begin{equation}\label{equation:1.1}
\res:\E_{k+1}(G_{k+1})\longrightarrow\E_{k+1}(G_k)
\end{equation}
is surjective.
\end{maintheorem}
Sections~\ref{sec:fixed-data} and~\ref{sec:real} describe the fixed normal data and prove Theorem~\ref{th:A}. Sections~\ref{sec:homology} and~\ref{sec:generators} prove Theorems~\ref{th:B} and~\ref{th:C}, respectively. Corollary~\ref{cor:generators} gives a geometric basis of $\E_{k+1}^0(G_k)$.
\par\endgroup
\begingroup
\setlength{\abovedisplayskip}{3.5pt plus 1pt minus 2pt}
\setlength{\belowdisplayskip}{3.5pt plus 1pt minus 2pt}
\setlength{\belowdisplayshortskip}{2pt plus 1pt minus 1pt}
\section{Effective actions and fixed normal data}\label{sec:fixed-data}
\subsection{Normal bundles of fixed components}\label{subsection:2.1}
Let $G_k$ act smoothly on a closed manifold $M^n$, and let $Y$ be a connected component of $M^{G_k}$. The group acts trivially on $TY$, and the normal fibers have no trivial summand. Write $\R_\chi$ for the real line on which $g$ acts by $(-1)^{\chi(g)}$. The normal bundle decomposes as
\[
\nu_Y\cong\bigoplus_{\chi\ne0}\xi_{Y,\chi}\otimes\R_\chi,\qquad
(\xi_{Y,\chi})_x=\Hom_{G_k}(\R_\chi,(\nu_Y)_x)\quad(x\in Y).
\]
Each multiplicity bundle $\xi_{Y,\chi}$ is an ordinary vector bundle on $Y$ with trivial $G_k$-action.

The dimension $i=\dim Y$ and the multiplicities $t_\chi=\operatorname{rank}\xi_{Y,\chi}$ determine a summand of
\begin{equation}\label{eq:data}
\D_n(G_k)=\bigoplus_{i+\sum_{\chi\ne0}t_\chi=n}\N_i\left(\prod_{\chi\ne0}BO(t_\chi)\right).
\end{equation}
Summing the normal data over the fixed components gives
\begin{equation}\label{equation:2.2}
\Phi_n:\N_n^{G_k}\longrightarrow\D_n(G_k),\qquad
\Phi_n[M]=\sum_{Y\in\pi_0(M^{G_k})}[Y;(\xi_{Y,\chi})_{\chi\ne0}].
\end{equation}
In each summand of~\eqref{eq:data}, equality of classes amounts to extending the labelled bundles over a bordism of their bases. For an equivariant bordism $W$, the multiplicity bundles on $W^{G_k}$ give these extensions, so $\Phi_n$ is well defined.
\begin{theorem}[Detection by fixed normal data {\normalfont\cite{Stong1970,tomDieck}}]\label{th:detect}
The map $\Phi_n$ is injective. In particular, a closed $G_k$-manifold with empty fixed set is equivariantly nullbordant.
\end{theorem}
For the bundle formulation see Firsching~\cite[Section~3.3 and Corollary~3.21]{Firsching}.

An element with identity derivative at $x\in Y$ fixes the component of $M$ containing $x$ by Bochner's theorem~\cite{Bochner}. The kernel of the $G_k$-action on that component is therefore $\bigcap_{t_\chi>0}\ker\chi$, trivial precisely when the normal weights span $G_k^*$.

\begin{remark}[Effective actions and connected representatives]\label{rem:connected}
For $n<k$, an effective action on a connected $n$-manifold has no fixed point, so $\E_n(G_k)=0$ by Theorem~\ref{th:detect}. For $n\ge k$ and $n\ge2$, every class in $\E_n(G_k)$ has a connected effective representative. Indeed, in each component the fixed sets of nonidentity elements are proper submanifolds. Their finite union misses a free orbit. Equivariant connected sums along such orbits~\cite[Section~1]{LCLS} join the components without changing the fixed normal data, hence preserve the class by Theorem~\ref{th:detect}.

For the zero class, independent sign changes on $k$ coordinate blocks of sizes $n-k+2,1,\ldots,1$ give an effective action on $S^n$ with no fixed point.
\end{remark}

\subsection{Decomposition by kernel}\label{subsection:2.2}
Let $[M]\in\N_n^{G_k}$. The union of components disjoint from $M^{G_k}$ is invariant and nullbordant by Theorem~\ref{th:detect}. Each remaining component is invariant since it contains a fixed point. Let $M_J$ be the union of the components that meet $M^{G_k}$ and on which the action has kernel $J$. The quotient $G_k/J$ acts component-wise effectively on $M_J$.

Pullback along $\pi_J:G_k\to G_k/J$ gives $[M]=\sum_J\pi_J^*[M_J]$, proving surjectivity of
\begin{equation}\label{equation:2.3}
\bigoplus_{J\le G_k}\E_n(G_k/J)\xrightarrow[\cong]{\ \sum_J \pi_J^*\ }\N_n^{G_k}.
\end{equation}

For injectivity, take $[M_J]\in\E_n(G_k/J)$ with $\sum_J\pi_J^*[M_J]=0$. By effectiveness, $\Phi_n(\pi_J^*[M_J])$ is supported on the summands of~\eqref{eq:data} with $\bigcap_{t_\chi>0}\ker\chi=J$. These summands are disjoint for distinct $J$, so $\Phi_n(\pi_J^*[M_J])=0$ for every $J$. Pullback preserves the fixed set and multiplicity bundles, and relabels the quotient weights injectively by $\chi\mapsto\chi\circ\pi_J$. The fixed normal data of $M_J$ therefore vanish, and Theorem~\ref{th:detect} for $G_k/J$ gives $[M_J]=0$.

For $n\ge1$, restricting~\eqref{equation:2.3} to actions with only isolated fixed points and identifying each $G_k/J$ with a complement of $J$ recovers the decomposition of Guan and Lü~\cite[Theorem~3.2]{GLring}.

\subsection{Point and circle data for effective actions on \texorpdfstring{$(k+1)$}{(k+1)}-manifolds}\label{sec:coords}
We specialize~\eqref{eq:data} and~\eqref{equation:2.2} to a closed $(k+1)$-manifold $M$ with a component-wise effective $G_k$-action. Each fixed component has codimension at least $k$ since its normal weights span $G_k^*$. Thus $M^{G_k}$ consists of isolated points and circles. At an isolated point the tangent weights give a monomial of degree $k+1$. At a fixed circle the $k$ normal weights form a basis of $G_k^*$. We obtain
\[
\Phi_{k+1}[M]\in
\underbrace{\bigoplus_{\tau}\N_0\!\left(\prod_{\chi\ne0}BO(t_\chi)\right)}_{\text{isolated points}}
\;\oplus\;
\underbrace{\bigoplus_{B}\N_1\!\left(\prod_{\chi\in B}BO(1)\right)}_{\text{fixed circles}}.
\]
Here $\tau$ ranges over formal monomials of degree $k+1$ in nonzero weights spanning $G_k^*$, and $B$ over unordered bases of $G_k^*$. In the summand indexed by $\tau$, $t_\chi$ is the multiplicity of $\chi$ in $\tau$.

Each product $\prod_{\chi\ne0}BO(t_\chi)$ is connected, so its degree-zero bordism group is $\Z$. We identify the first sum with the vector space $\Pt$ having these monomials as a basis.
Summing the tangent weight monomials $\tau_x$ modulo two gives the \emph{point datum}
\[
 p(M)=\sum_{x\in M^{G_k}\,\text{isolated}}\tau_x\in\Pt.
\]

Let $B_C$ be the normal weight basis of a fixed circle $C$. In the decomposition of Section~\ref{subsection:2.1}, each $\xi_{C,\chi}$ with $\chi\in B_C$ is a real line bundle. Applying~\cite[Theorem~17.1]{CF} to finite skeleta gives the standard isomorphisms
\begin{equation}\label{equation:2.4}
\N_1\!\left(\prod_{\chi\in B}BO(1)\right)
 \cong H_1\!\left(\prod_{\chi\in B}BO(1);\Z\right)
 \cong\bigoplus_{\chi\in B}\Z\cong G_k.
\end{equation}
We say that $C$ has \emph{type $B$} if $B_C=B$. Under~\eqref{equation:2.4}, the circle $C$ with its labelled normal lines represents a vector $\epsilon_C\in G_k$, called the \emph{normal monodromy} of $C$. It is characterized by
\[
 \chi(\epsilon_C)=\langle w_1(\xi_{C,\chi}),[C]_2\rangle
 \qquad(\chi\in B).
\]
Thus $\chi(\epsilon_C)=1$ precisely when the weight-$\chi$ line is Möbius.

Applying~\eqref{equation:2.4} to each summand indexed by a basis $B$ identifies the circle part with $\Cir=\bigoplus_B G_k$. Grouping the fixed circles by type gives the \emph{circle datum}
\begin{equation}\label{equation:2.5}
 \ell(M)=\bigl(\ell_B(M)\bigr)_B\in\Cir,\qquad
 \ell_B(M)=\sum_{C:\,B_C=B}\epsilon_C .
\end{equation}
For $\chi\in B$, $\chi(\ell_B(M))$ counts modulo two the circles $C$ of type $B$ for which $\xi_{C,\chi}$ is Möbius. By~\eqref{equation:2.4}, $\ell(M)=0$ if and only if, for every $B$, the union of the fixed circles of type $B$ bounds a compact surface over which all the labelled line bundles extend.

For $g\in\Aut$, precomposing the $G_k$-action with $g^{-1}$ sends each weight $\chi$ to $g\chi=\chi\circ g^{-1}$ and $\epsilon_C$ to $g\epsilon_C$, so $(g\ell)_{gB}=g\ell_B$. By Theorem~\ref{th:detect}, the restriction of~\eqref{equation:2.2} to $\E_{k+1}(G_k)$ gives the $\Aut$-equivariant injection
\begin{equation}\label{eq:coords}
\Phi_{k+1}:\E_{k+1}(G_k)\hookrightarrow\Pt\oplus\Cir,\qquad
[M]\longmapsto(p(M),\ell(M)).
\end{equation}
A pair $(p,\ell)\in\Pt\oplus\Cir$ is \emph{realizable} if it lies in the image of~\eqref{eq:coords}.
\par\endgroup

\begingroup
\setlength{\abovedisplayskip}{4pt plus 2pt minus 2pt}
\setlength{\belowdisplayskip}{4pt plus 2pt minus 2pt}
\setlength{\belowdisplayshortskip}{3pt plus 1pt minus 1pt}
\section{Realization of fixed normal data}\label{sec:real}
We reduce the realization problem in~\eqref{eq:coords} to actions with only isolated fixed points.

\subsection{Realization of circle data by projective bundles}\label{sec:circle-bundles}
Let $B$ be a basis of $G_k^*$ with dual basis $B^\vee=\{\alpha_\chi:\chi\in B\}$. For $\rho\in B$, we realize $\alpha_\rho$ in the $B$-summand of $\Cir$ by the projective plane bundle
\begin{equation}\label{equation:3.6}
\begin{aligned}
 Z&=\mathbb P\Bigl(\R_0\oplus\bigoplus_{\chi\in B\setminus\{\rho\}}\R_\chi\Bigr)\cong\mathbb{RP}^{k-1},\\
 Q_{B,\rho}&=\mathbb P\bigl((Z\times\R_0)\oplus\gamma\oplus(Z\times\R_\rho)\bigr)\longrightarrow Z.
\end{aligned}
\end{equation}
Here $\mathbb P$ parametrizes lines, $\gamma$ is the tautological line over $Z$, and $G_k$ acts diagonally.

\begin{lemma}\label{lem:basic-bundle}
The $G_k$-action on the closed connected manifold $Q_{B,\rho}$ is effective. Its fixed set consists of $3k-2$ isolated points and one circle $C$ of type $B$ with $\epsilon_C=\alpha_\rho$.
\end{lemma}
\begin{proof}
The fixed points of $Z$ are the coordinate lines $q_\chi=[\R_\chi]$ for $\chi=0$ or $\chi\in B\setminus\{\rho\}$. Since $\gamma_{q_\chi}=\R_\chi$, the fiber over $q_\chi$ is $\mathbb P(\R_0\oplus\R_\chi\oplus\R_\rho)$. Over $q_0$ the two trivial summands give the fixed circle $C=\mathbb P(\R_0\oplus\gamma_{q_0})$, while $\R_\rho$ gives the isolated point $(q_0,[\R_\rho])$. Over each $q_\chi$ with $\chi\ne0$ the three weights are distinct, so the three coordinate lines are isolated fixed points.

At $[L]\in C$ the tangent space to the fiber is $\Hom_{\R}\bigl(L,(\R_0^{\oplus 2}\oplus\R_\rho)/L\bigr)$~\cite[Lemma~4.4]{MS}. Thus the vertical normal line is $\eta^*\otimes(C\times\R_\rho)$, where $\eta$ is the tautological line on $C$. Splitting off the base directions $C\times T_{q_0}Z$ by an invariant metric gives
\begin{equation}\label{equation:3.13}
 \nu_C\cong\bigl(\eta^*\otimes(C\times\R_\rho)\bigr)\oplus\bigoplus_{\chi\in B\setminus\{\rho\}}(C\times\R_\chi).
\end{equation}
Thus $C$ has type $B$ and only the weight-$\rho$ line is Möbius, so $\epsilon_C=\alpha_\rho$. The normal weights span $G_k^*$, so the action is effective.
\end{proof}

For $\ell\in\Cir$, set
\begin{equation}\label{eq:bundle-sum}
 Q_\ell=\bigsqcup_B\ \bigsqcup_{\substack{\rho\in B\\ \rho(\ell_B)=1}}Q_{B,\rho}.
\end{equation}

\begin{proposition}\label{prop:bundle-data}
Every $\ell\in\Cir$ occurs as the circle datum of a closed connected $(k+1)$-manifold with an effective $G_k$-action. The disjoint union~\eqref{eq:bundle-sum} satisfies $\ell(Q_\ell)=\ell$, and the map $\ell\mapsto p(Q_\ell)$ is linear and $\Aut$-equivariant.
\end{proposition}
\begin{proof}
By Lemma~\ref{lem:basic-bundle}, $\ell_B(Q_\ell)=\sum_{\rho\in B}\rho(\ell_B)\alpha_\rho=\ell_B$ for each $B$. Remark~\ref{rem:connected} gives a connected effective representative of $[Q_\ell]$ with the same circle datum.

Summing the point data in~\eqref{eq:bundle-sum} gives
\begin{equation}\label{equation:3.17}
 p(Q_\ell)=\sum_B\sum_{\rho\in B}\rho(\ell_B)p(Q_{B,\rho}).
\end{equation}
Relabelling by $g\in\Aut$ carries $Q_{B,\rho}$ to $Q_{gB,g\rho}$ and hence $Q_\ell$ to $Q_{g\ell}$ by~\eqref{eq:bundle-sum}.
\end{proof}

\subsection{Reduction to isolated fixed points}\label{sec:reduction}
To remove fixed circles with vanishing total datum, we use the standard disk bundle construction in equivariant bordism~\cite[proof of Proposition~3.14]{Firsching}. Pergher~\cite[p.~1857]{Pergher2008} states the replacement result for $G_2$.

\begin{lemma}[Replacement of fixed components]\label{lem:replace-fixed}
Let $F\sqcup Y_0$ be the fixed set of a closed $G_k$-manifold $M^n$, with normal bundles $\nu_F$ and $\nu_0$, respectively. Suppose $(Y_1,\nu_1)$ represents the same element of $\D_n(G_k)$ as $(Y_0,\nu_0)$. Then $M$ is equivariantly bordant to a closed $G_k$-manifold $N^n$ with
\[
 N^{G_k}=F\sqcup Y_1,\qquad
 \nu_{F\subset N}\cong_{G_k}\nu_F,\qquad
 \nu_{Y_1\subset N}\cong_{G_k}\nu_1.
\]
\end{lemma}
\begin{proof}
By Section~\ref{subsection:2.1}, the labelled bundles extend over a bordism from $Y_0$ to $Y_1$, taken separately in each summand of~\eqref{eq:data}. Give the bordism the trivial $G_k$-action and let $\nu$ be the sum of the extended bundles with their prescribed weights.

The disk bundle $D(\nu)$ has boundary faces $D(\nu_0)$, $D(\nu_1)$ and $S(\nu)$. Attach $D(\nu)$ to $M\times[0,1]$ by identifying its face $D(\nu_0)$ with an equivariant tubular neighborhood of $Y_0$ in $M\times\{1\}$. Smoothing the corners gives an equivariant bordism from $M$ to
\[
 N=\bigl(M\setminus\operatorname{int}D(\nu_0)\bigr)
 \cup_{S(\nu_0)}S(\nu)
 \cup_{S(\nu_1)}D(\nu_1).
\]
The first piece contains $F$ with its original normal bundle. Since all fiber weights of $\nu$ are nonzero, $S(\nu)^{G_k}=\emptyset$ and the fixed set of $D(\nu_1)$ is its zero section $Y_1$.
\end{proof}

\begin{proposition}\label{prop:reduction}
For $(p,\ell)\in\Pt\oplus\Cir$ we have
\begin{equation}\label{eq:reduce}
 (p,\ell)\in\operatorname{Im}\Phi_{k+1}
 \quad\Longleftrightarrow\quad
 (p+p(Q_\ell),0)\in\Phi_{k+1}\bigl(\E_{k+1}^0(G_k)\bigr).
\end{equation}
\end{proposition}
\begin{proof}
Suppose that $\Phi_{k+1}[M]=(p,\ell)$. By Proposition~\ref{prop:bundle-data}, $M$ and $Q_\ell$ have the same circle datum. Hence $M\sqcup Q_\ell$ has point datum $p+p(Q_\ell)$ and circle datum zero.
By Section~\ref{sec:coords}, the fixed circles of $M\sqcup Q_\ell$ with their normal bundles together represent zero in $\D_{k+1}(G_k)$. Lemma~\ref{lem:replace-fixed} removes these circles by bordism and preserves the isolated points and their tangent representations. From the resulting manifold we discard all components without fixed points, as in Section~\ref{subsection:2.2}. The remaining components are effective since the tangent representations at their fixed points are faithful. Thus $[M\sqcup Q_\ell]\in\E_{k+1}^0(G_k)$.

Conversely, choose a component-wise effective representative $N$ with only isolated fixed points such that $p(N)=p+p(Q_\ell)$. Then $N\sqcup Q_\ell$ has circle datum $\ell$ and point datum $p(N)+p(Q_\ell)=p$.
\end{proof}

For each fixed $\ell\in\Cir$, \eqref{eq:reduce} shows that the realizable point data form the affine subspace
\[
 p(Q_\ell)+\{p(N)\mid [N]\in\E_{k+1}^0(G_k)\}\subseteq\Pt.
\]
Since $\Phi_{k+1}$ is injective, this subspace has dimension $\dim\E_{k+1}^0(G_k)$.

Propositions~\ref{prop:bundle-data} and~\ref{prop:reduction}, together with this injectivity, give the split exact sequence of $\Z[\Aut]$-modules
\begin{equation}\label{equation:3.22}
 0\longrightarrow\E_{k+1}^0(G_k)
 \mathrel{\mathop{\substack{
   \textstyle\lhook\joinrel\xrightarrow{\hspace{6.1em}}\\[-3pt] 
   \textstyle\xleftarrow{\hspace{6.3em}}
 }}\limits_{[M]\mapsto[M]+[Q_{\ell(M)}]}}
 \E_{k+1}(G_k)
 \mathrel{\mathop{\substack{
   \textstyle\xrightarrow{\hspace{4.2em}}\\[-3pt]
   \textstyle\xleftarrow{\hspace{4.2em}}
 }}\limits^{[M]\mapsto\ell(M)}_{\ell\mapsto[Q_\ell]}}
 \Cir\longrightarrow0.
\end{equation}

\subsection{The isolated fixed point criterion of Chen, Li and Lü}\label{sec:duality}
By~\eqref{eq:reduce}, it remains to decide whether $p+p(Q_\ell)$ can be realized with only isolated fixed points. We use the criterion of Chen, Li and Lü~\cite{CLL}.

For a monomial $\tau\in\Pt$, order its weights so that their unique nonzero relation takes the form
\[
 \tau=\chi_0\chi_1\cdots\chi_k,\qquad
 \chi_0=\chi_1+\cdots+\chi_{j+1},\qquad 0\le j\le k-1.
\]
Let $\alpha_1,\ldots,\alpha_k$ be dual to the basis $\chi_1,\ldots,\chi_k$ and put
\[
 \sigma=\{\alpha_1,\ldots,\alpha_{j+1}\},\qquad S=\{\alpha_{j+2},\ldots,\alpha_k\}.
\]
Thus $\sigma$ is a $j$-simplex of the independence complex $\X$ and $S$ is maximal in its link.

For $1\le h\le j+1$, exchanging $\chi_h$ with $\chi_0$ leaves $S$ unchanged and replaces $\sigma$ by
\[
 \{\alpha_h\}\cup\{\alpha_i+\alpha_h:1\le i\le j+1,\ i\ne h\}.
\]
This amounts to choosing $\alpha_h$ as the new origin in $\{0\}\cup\sigma$. These exchanges generate the equivalence relation $\sim$ on $j$-simplices~\cite[Proposition~3.2]{CLL}. Choosing any weight in the relation as $\chi_0$ gives the same chain~\cite[Definition~3.5 and Lemma~3.7]{CLL}
\begin{equation}\label{eq:point-term}
 \Dp(\tau)=c(\sigma)\otimes[S],\qquad
 c(\sigma)=\sum_{\sigma'\sim\sigma}[\sigma'].
\end{equation}
For $j=0$, $c(\sigma)=[\alpha_1]$.

We take chains, homology and tensor products over $\Z$. We write $\Cred_\bullet$ for the augmented simplicial chain complex, with $[\emptyset]$ in degree $-1$. The double complex in~\cite[Definition~3.9 and Section~5.1]{CLL} has chain groups
\[
 \mathfrak B_{j,q}(G_k)=
 \left\{\begin{array}{@{}l@{\quad}l@{\quad}l@{}}
 G_k\otimes\Cred_q(\X),
   &j=-1, &-1\le q\le k-2,\\[5pt]
 \displaystyle\bigoplus_{\sigma}\Z\,c(\sigma)\otimes\Cred_q(\LK(\sigma)),
   &0\le j\le k-1, &-1\le q\le k-j-2,\\[6pt]
 0,&\multicolumn{2}{@{}l}{\text{otherwise},}
 \end{array}\right.
\]
where $\sigma$ runs over one representative of each class of $j$-simplices. Equivalent simplices have the same span and hence the same link in $\X$.

Only columns $j\ge0$ contribute to the top chain group of the total complex,
\[
 \mathfrak B_{k-2}(G_k)=\bigoplus\nolimits_{j=0}^{k-1}\mathfrak B_{j,k-j-2}(G_k).
\]
Extending~\eqref{eq:point-term} linearly gives an isomorphism~\cite[Proposition~3.10 and (10)]{CLL}
\begin{equation}\label{eq:cll-duality}
 \Dp:\Pt\xrightarrow{\cong}\mathfrak B_{k-2}(G_k).
\end{equation}
For any $\alpha\in\sigma$, the total boundary $\bd=d_h+d_v$ is given by~\cite[Propositions~4.6 and~5.1]{CLL}
\begin{equation}\label{eq:repeated}
 \bd\Dp(\tau)=
 \underbrace{%
 \begin{cases}
 \alpha\otimes[S], &j=0,\\[3pt]
 \displaystyle\Bigl(\sum_{\beta\in\sigma}c(\sigma\setminus\{\beta\})+
 c\bigl((\sigma\setminus\{\alpha\})+\alpha\bigr)\Bigr)\otimes[S], &j\ge1
 \end{cases}}_{d_h\Dp(\tau)\ \text{in column }j-1}
 +\underbrace{c(\sigma)\otimes d^X[S]}_{d_v\Dp(\tau)\ \text{in column }j}.
\end{equation}
Here $+\alpha$ denotes translation, and $d^X$ is the augmented boundary on $\X$ and its links.

For $p\in\Pt$, Chen, Li and Lü~\cite[Theorem~4.7]{CLL} proved that
\begin{equation}\label{eq:isolated}
 (p,0)\in\Phi_{k+1}\bigl(\E_{k+1}^0(G_k)\bigr)
 \quad\Longleftrightarrow\quad
 \bd\sum_{\tau\in\operatorname{supp}p}\Dp(\tau)=0.
\end{equation}
Applying~\eqref{eq:isolated} to the point datum $p+p(Q_\ell)$ in~\eqref{eq:reduce} gives
\begin{equation}\label{eq:boundary-comparison}
 (p,\ell)\in\operatorname{Im}\Phi_{k+1}
 \quad\Longleftrightarrow\quad
 \bd\Dp(p)=\bd\Dp\bigl(p(Q_\ell)\bigr).
\end{equation}

\subsection{The circle contribution to the boundary}\label{sec:circle-boundary}
To compute $\bd\Dp(p(Q_\ell))$ directly from $\ell$, we use the natural isomorphism
\begin{equation}\label{eq:circle-duality}
 \Dc:\Cir\xrightarrow{\cong}G_k\otimes\Cred_{k-1}(\X),\qquad
 \ell\longmapsto\sum_B\ell_B\otimes[B^\vee],
\end{equation}
induced by the bijection $B\mapsto B^\vee$ between bases of $G_k^*$ and $(k-1)$-simplices of $\X$. By~\eqref{equation:2.5}, each fixed circle $C$ contributes $\epsilon_C\otimes[B_C^\vee]$ to $\Dc(\ell(M))$.

At an isolated fixed point $(q_\chi,[L])$ of the bundle $Q_{B,\rho}\to Z$ in~\eqref{equation:3.6}, the tangent representation splits as
\[
 T_{(q_\chi,[L])}Q_{B,\rho}
 \cong T_{q_\chi}Z\oplus
 \Hom_{\R}\bigl(L,(\R_0\oplus\R_\chi\oplus\R_\rho)/L\bigr).
\]
The tangent weights of $Z$ at $q_\chi$ are obtained by adding $\chi$ to the weights of the other coordinate lines of $Z$. Similarly, the vertical weights are obtained by adding the weight of $L$ to the other two weights in the fiber. In particular, the isolated point over $q_0$ has vertical weights $\rho,\rho$. Thus
\begin{equation}\label{equation:3.15}
 p(Q_{B,\rho})=\rho^2\prod_{\psi\in B\setminus\{\rho\}}\psi
 +\sum_{\chi\in B\setminus\{\rho\}}
 \chi\Bigl(\prod_{\psi\in B\setminus\{\rho,\chi\}}(\chi+\psi)\Bigr)
 \bigl(\chi\rho+\chi(\chi+\rho)+\rho(\chi+\rho)\bigr).
\end{equation}
Here $\chi+\psi$ and $\chi+\rho$ each denote a single weight. The three products in the last parentheses are the vertical weight monomials at the lines $\R_0$, $\R_\chi$ and $\R_\rho$ over $q_\chi$, respectively.

\begin{lemma}\label{lem:point-correction}
For every $\ell\in\Cir$,
\begin{equation}\label{eq:bundle-boundary}
 \bd\Dp\bigl(p(Q_\ell)\bigr)=(\mathrm{id}_{G_k}\otimes d^X)\Dc(\ell).
\end{equation}
\end{lemma}
\begin{proof}
By linearity and~\eqref{equation:3.17}, it suffices to take $\ell=\ell(Q_{B,\rho})$, for which $\Dc(\ell)=\alpha_\rho\otimes[B^\vee]$.
Apply~\eqref{eq:point-term} to~\eqref{equation:3.15} term by term. In both tables $\psi$ ranges over $B$ with the indicated exclusions, and the last three rows occur for each $\chi\in B\setminus\{\rho\}$.
\begingroup
\small
\renewcommand{\arraystretch}{1.52}
\[
\begin{array}{@{}c@{\quad}l@{\quad}l@{}}
 x & \tau_x & \Dp(\tau_x)\\ \hline
 (q_0,[\R_\rho]) &
 \rho^2\prod_{\psi\ne\rho}\psi &
 [\alpha_\rho]\otimes[B^\vee\setminus\{\alpha_\rho\}]\\
 (q_\chi,[\R_0]) &
 \chi^2\rho\prod_{\psi\ne\rho,\chi}(\chi+\psi) &
 [\sum_{\psi\ne\rho}\alpha_\psi]\otimes[B^\vee\setminus\{\alpha_\chi\}]\\
 (q_\chi,[\R_\chi]) &
 \chi^2(\chi+\rho)\prod_{\psi\ne\rho,\chi}(\chi+\psi) &
 [\sum_{\psi}\alpha_\psi]\otimes[B^\vee\setminus\{\alpha_\chi\}]\\
 (q_\chi,[\R_\rho]) &
 \chi\rho(\chi+\rho)\prod_{\psi\ne\rho,\chi}(\chi+\psi) &
 c\bigl(\{\alpha_\rho,\sum_{\psi\ne\rho}\alpha_\psi\}\bigr)
 \otimes[B^\vee\setminus\{\alpha_\rho,\alpha_\chi\}]
\end{array}
\]
\endgroup
By~\eqref{eq:repeated}, the two parts of $\bd\Dp(\tau_x)$ are
\begingroup
\small
\renewcommand{\arraystretch}{1.52}
\[
\begin{array}{@{}c@{\quad}l@{\quad}l@{}}
 x & d_h\Dp(\tau_x) & d_v\Dp(\tau_x)\\ \hline
 (q_0,[\R_\rho]) &
 \alpha_\rho\otimes[B^\vee\setminus\{\alpha_\rho\}] &
 [\alpha_\rho]\otimes d^X[B^\vee\setminus\{\alpha_\rho\}]\\
 (q_\chi,[\R_0]) &
 \bigl(\sum_{\psi\ne\rho}\alpha_\psi\bigr)\otimes[B^\vee\setminus\{\alpha_\chi\}] &
 [\sum_{\psi\ne\rho}\alpha_\psi]\otimes d^X[B^\vee\setminus\{\alpha_\chi\}]\\
 (q_\chi,[\R_\chi]) &
 \bigl(\sum_{\psi}\alpha_\psi\bigr)\otimes[B^\vee\setminus\{\alpha_\chi\}] &
 [\sum_{\psi}\alpha_\psi]\otimes d^X[B^\vee\setminus\{\alpha_\chi\}]\\
 (q_\chi,[\R_\rho]) &
 \bigl([\alpha_\rho]+[\sum_{\psi\ne\rho}\alpha_\psi]+[\sum_{\psi}\alpha_\psi]\bigr)
 \otimes[B^\vee\setminus\{\alpha_\rho,\alpha_\chi\}] &
 c\bigl(\{\alpha_\rho,\sum_{\psi\ne\rho}\alpha_\psi\}\bigr)
 \otimes d^X[B^\vee\setminus\{\alpha_\rho,\alpha_\chi\}]
\end{array}
\]
\endgroup
Since $(d^X)^2=0$,
\[
 \sum_{\chi\ne\rho}[B^\vee\setminus\{\alpha_\rho,\alpha_\chi\}]
 =d^X[B^\vee\setminus\{\alpha_\rho\}]
 =\sum_{\chi\ne\rho}d^X[B^\vee\setminus\{\alpha_\chi\}].
\]
Sum rows 2--4 over $\chi\in B\setminus\{\rho\}$, counting row 1 once. The horizontal sum from row 4 cancels the vertical contributions from rows 1--3. The vertical sum from row 4 vanishes. The remaining horizontal terms give
\[
 \bd\Dp\bigl(p(Q_{B,\rho})\bigr)
 =\sum_{\chi\in B}\alpha_\rho\otimes[B^\vee\setminus\{\alpha_\chi\}]
 =\alpha_\rho\otimes d^X[B^\vee].\qedhere
\]
\end{proof}

\begin{remark}
For $k\ge2$, the isolated fixed points of $Q_{B,\rho}$ realize the chains $x$ and $y$ constructed by Chen, Li and Lü~\cite[proof of Lemma~5.2, case~\textup{(3)}]{CLL} for $\sigma=B^\vee$ and $\alpha_0=\alpha_k=\alpha_\rho$. In the first table, the $\Dp$-terms in rows~1--3 sum to $x$ and those in row~4 sum to $y$.
\end{remark}

\subsection{The extended complex and proof of Theorem~\ref{th:A}}\label{sec:extended-complex}
By~\eqref{eq:bundle-boundary}, the circles contribute $(\mathrm{id}_{G_k}\otimes d^X)\Dc(\ell)$ to the boundary in~\eqref{eq:boundary-comparison}. To combine the point and circle contributions in a single boundary map, we extend the total complex of Chen, Li and Lü in its top degree. Set
\[
 \EC_n(G_k)=
 \begin{cases}
 \mathfrak B_{k-2}(G_k)\oplus\bigl(G_k\otimes\Cred_{k-1}(\X)\bigr),&n=k-2,\\[2pt]
 \mathfrak B_n(G_k),&n\ne k-2.
 \end{cases}
\]
The boundary agrees with $\bd$ except in top degree, where
\[
 \partial_{k-2}\colon\EC_{k-2}(G_k)\longrightarrow\mathfrak B_{k-3}(G_k),
 \qquad (x,y)\longmapsto\bd x+(\mathrm{id}_{G_k}\otimes d^X)y.
\]
By~\eqref{eq:circle-duality} and~\eqref{eq:bundle-boundary}, $\partial^2(x,\Dc(\ell))=\bd^2\bigl(x+\Dp(p(Q_\ell))\bigr)=0$.
Since $(gB)^\vee=gB^\vee$ for $g\in\Aut$, \eqref{eq:cll-duality} and~\eqref{eq:circle-duality} give the $\Aut$-equivariant isomorphism
\[
 D:\Pt\oplus\Cir\xrightarrow{\cong}\EC_{k-2}(G_k),\qquad
 (p,\ell)\longmapsto\Dp(p)+\Dc(\ell).
\]

\begin{proof}[Proof of Theorem~\ref{th:A}]
By~\eqref{eq:boundary-comparison} and~\eqref{eq:bundle-boundary}, $(p,\ell)$ is realizable precisely when $\bd\Dp(p)=(\mathrm{id}_{G_k}\otimes d^X)\Dc(\ell)$. Over $\Z$ this is equivalent to $\partial_{k-2}D(p,\ell)=0$. Expanding both sides by linearity and~\eqref{eq:circle-duality} gives the stated formula.

Suppose $\partial_{k-2}D(p,\ell)=0$. If $Y=\emptyset$, use the sphere in Remark~\ref{rem:connected}. Otherwise choose $N$ with $\Phi_{k+1}[N]=(p,\ell)$. By Section~\ref{sec:coords}, the fixed normal data of $N$ and the prescribed pair $(Y,\nu)$ represent the same class in $\D_{k+1}(G_k)$. Lemma~\ref{lem:replace-fixed} with $F=\emptyset$ thus gives an equivariantly bordant manifold with fixed set $Y$ and normal bundle $\nu$. Retain only the components meeting $Y$. The action on each is effective since the normal representations are faithful. Join these components along free orbits as in Remark~\ref{rem:connected}.
\end{proof}

\begin{corollary}\label{cor:top-homology}
There is an $\Aut$-equivariant isomorphism
\begin{equation}\label{eq:top-homology}
 \E_{k+1}(G_k)\xrightarrow[\cong]{\ D\circ\Phi_{k+1}\ }
 \ker\partial_{k-2}=H_{k-2}(\EC_\bullet(G_k)).
\end{equation}
\end{corollary}
\begin{proof}
By~\eqref{eq:coords} and Theorem~\ref{th:A}, $D\circ\Phi_{k+1}$ identifies $\E_{k+1}(G_k)$ with the top cycles. There are no boundaries in this degree.
\end{proof}

\section{The top homology of the extended complex}\label{sec:homology}
For $k\ge2$, the splitting~\eqref{equation:3.22} and~\cite[Theorem~1.2]{CLL} already determine $\dim\E_{k+1}(G_k)$. Computing the homology in~\eqref{eq:top-homology} by the column filtration also identifies the successive quotients whose bases we lift in Section~\ref{sec:generators}.

In Section~\ref{sec:extended-complex} we obtained $\EC_\bullet(G_k)$ by adjoining the circle summand $G_k\otimes\Cred_{k-1}(\X)$ to $\mathfrak B_\bullet(G_k)$ in degree $k-2$. Chen, Li and Lü~\cite[Sections~5.1--5.2]{CLL} realize $\mathfrak B_\bullet(G_k)$ as the total complex of $\mathfrak B_{\bullet,\bullet}(G_k)$. As recalled in Section~\ref{sec:duality}, column $-1$ is the augmented complex $G_k\otimes\Cred_\bullet(\X)$ truncated above degree $k-2$. The boundary of the circle summand is precisely the missing top differential. We therefore complete this column by placing the summand in bidegree $(-1,k-1)$.
\[
 \begin{array}{c@{\quad}c}
 G_k\otimes\Cred_{k-1}(\X)&\\[2pt]
 \big\downarrow\rlap{$\scriptstyle\,d_v=\mathrm{id}_{G_k}\otimes d^X$}&\\[1pt]
 G_k\otimes\Cred_{k-2}(\X)&\xleftarrow{\hspace{5pt}d_h\hspace{5pt}}\ \mathfrak B_{0,k-2}(G_k).
 \end{array}
\]
All other groups and maps remain unchanged. Since $d_h$ is zero on column $-1$, we have $d_hd_v=d_vd_h=0$ on the new summand. The resulting double complex satisfies
\[
 \operatorname{Tot}\bigl(\EC_{\bullet,\bullet}(G_k)\bigr)=\EC_\bullet(G_k),
 \qquad \partial=d_h+d_v.
\]

Write $D(p,\ell)=\sum_{r=-1}^{k-1}z_r$ with $z_r\in\EC_{r,k-r-2}(G_k)$. In each column the cycle condition of Theorem~\ref{th:A} reads
\[
 d_vz_j+d_hz_{j+1}=0\qquad(-1\le j\le k-2).
\]
In column $-1$ this gives $d_hz_0=(\mathrm{id}_{G_k}\otimes d^X)\Dc(\ell)$. By~\eqref{eq:point-term}, precisely the monomials with a repeated weight contribute to $z_0$.

Relabelling commutes with $d_h$ and $d_v$ and preserves the column filtration $F_j\EC_n(G_k)=\bigoplus_{p\le j}\EC_{p,n-p}(G_k)$. The associated graded complex has terms $E^0_{j,q}\cong\EC_{j,q}(G_k)$ and differential $d^0=d_v$, since $d_h$ lowers the column index by one. This finite filtration gives a convergent homological spectral sequence~\cite[Theorem~5.5.1 and Section~5.6]{Weibel}
\[
 E^1_{j,q}=H_q\bigl(\EC_{j,\bullet}(G_k),d_v\bigr)
 \quad\Longrightarrow\quad H_{j+q}\bigl(\EC_\bullet(G_k)\bigr).
\]
For $k\ge2$, the $E^1$-page of Chen, Li and Lü~\cite[Section~5.4]{CLL} has just one term off the diagonal $j+q=k-2$, in bidegree $(-1,k-2)$. In the completed column $-1$ this term vanishes, since $\Hred_{k-2}(\X)=0$~\cite{BVV,Bjorner}.

For $[M]\in\E_{k+1}(G_k)$, write $D(\Phi_{k+1}[M])=\sum_r z_r$ as above. Since there are no boundaries in degree $k-2$, \eqref{eq:top-homology} identifies the filtration on top homology with
\[
 0=F_{-2}\subseteq F_{-1}\subseteq\cdots\subseteq F_{k-1}=\E_{k+1}(G_k),
 \qquad F_j=\{[M]\mid z_r=0\text{ for }r>j\}.
\]
\begin{proposition}\label{prop:column-homology}
The $E^1$-page is concentrated in total degree $k-2$, with
\begin{equation}\label{eq:first-page}
 E^1_{j,k-j-2}=
 \begin{cases}
 G_k\otimes\Hred_{k-1}(\X),&j=-1,\\[3pt]
 \displaystyle\bigoplus_{\sigma}\Z\,c(\sigma)\otimes\Hred_{k-j-2}(\LK(\sigma)),&0\le j\le k-1,
 \end{cases}
\end{equation}
where $\sigma$ runs over one representative of each equivalence class of $j$-simplices. The spectral sequence collapses at $E^1$, and column projection induces the $\Aut$-equivariant isomorphism
\begin{equation}\label{eq:column-quotient}
 F_j/F_{j-1}\xrightarrow{\ \cong\ } E^1_{j,k-j-2},
 \qquad [M]+F_{j-1}\longmapsto [z_j]
 \qquad(-1\le j\le k-1).
\end{equation}
\end{proposition}
\begin{proof}
On each link factor $d_v$ is the augmented simplicial boundary. For a $j$-simplex $\sigma$, $\Hred_q(\LK(\sigma))=0$ for $q\ne k-j-2$~\cite{BVV,Bjorner}. This gives~\eqref{eq:first-page}, with $\LK(\emptyset)=\X$ for $j=-1$ and $\Hred_{-1}(\{\emptyset\})=\Z$ for $j=k-1$.

Since $d^r$ lowers total degree by one for $r\ge1$, the spectral sequence collapses at $E^1$. For the column filtration, the convergence isomorphism $F_j/F_{j-1}\cong E^\infty_{j,k-j-2}=E^1_{j,k-j-2}$ is induced by $\sum_{r\le j}z_r\mapsto[z_j]$, giving~\eqref{eq:column-quotient}.
\end{proof}
\par\endgroup

\begin{proof}[Proof of Theorem~\ref{th:B}]
Let $f_{j,k}$ denote the number of $j$-simplices of $\X$ and $A_{j,k}$ the top reduced Betti number of the link of any such simplex. Each equivalence class of $j$-simplices has size $1$ for $j=0$ and $j+2$ for $j\ge1$~\cite[Proposition~3.2\textup{(3)--(4)}]{CLL}. Thus~\eqref{eq:first-page} gives
\begin{equation}\label{eq:column-dimensions}
 \dim_{\Z} E^1_{j,k-j-2}=
 \begin{cases}
 kA_{-1,k},&j=-1,\\
 A_{0,k}f_{0,k},&j=0,\\
 A_{j,k}f_{j,k}/(j+2),&1\le j\le k-1.
 \end{cases}
\end{equation}
By~\eqref{eq:column-quotient}, summing~\eqref{eq:column-dimensions} over $-1\le j\le k-1$ gives the stated formula.
\end{proof}

For $-1\le j\le k-1$, the formulas in~\cite{BVV} and~\cite[Section~5.3, (20)--(22)]{CLL} give
\[
 f_{j,k}=\frac{\prod_{i=0}^{j}(2^k-2^i)}{(j+1)!},
 \qquad
 A_{j,k}=\sum_{s=0}^{k-j-1}(-1)^{k-j-1-s}
 \frac{\prod_{i=1}^{s}(2^k-2^{j+i})}{s!},
\]
where empty products equal $1$.

Since $\Cir$ has one copy of $G_k$ for each unordered basis, the split exact sequence~\eqref{equation:3.22} gives
\begin{equation}\label{eq:isolated-dimension}
 \dim\E_{k+1}^0(G_k)=\dim\E_{k+1}(G_k)-k f_{k-1,k}.
\end{equation}
For $k\ge2$, combining~\eqref{eq:isolated-dimension} with Theorem~\ref{th:B} and $A_{k-1,k}=1$ recovers the formula of Chen, Li and Lü~\cite[Theorem~1.2]{CLL} without computing $d^1$ or $d^2$ in their spectral sequence.

The dimensions for the first six ranks are\begingroup\renewcommand{\arraystretch}{1.18}
\[
\begin{array}{c|r|r|r}
k&\dim\E_{k+1}(G_k)&\dim\Cir&\dim\E_{k+1}^0(G_k)\\\hline
1&1&1&0\\
2&6&6&0\\
3&116&84&32\\
4&6{,}537&3{,}360&3{,}177\\
5&1{,}135{,}804&416{,}640&719{,}164\\
6&644{,}292{,}963&167{,}989{,}248&476{,}303{,}715
\end{array}
\]
\endgroup

\begingroup
\setlength{\abovedisplayskip}{4pt plus 2pt minus 2pt}
\setlength{\belowdisplayskip}{4pt plus 2pt minus 2pt}
\setlength{\belowdisplayshortskip}{3pt plus 1pt minus 1pt}
\section{From link cycles to generalized real Bott manifolds}\label{sec:generators}
The dimension formula in Theorem~\ref{th:B} uses the ranks of the link homology groups in~\eqref{eq:first-page}. To construct the geometric basis in Theorem~\ref{th:C}, we begin in Section~\ref{subsection:5.1} with explicit cycles $z(T)$ representing Björner's basis for each of these groups. We express each $z(T)$ as a sum over the vertices of a product of simplices $P(T)$.

Fix a basis $e_1,\ldots,e_k$ of $G_k$ and let $\sigma$ range over the $j$-simplices chosen in~\eqref{eq:first-page}. To lift each basis element of $E^1_{j,k-j-2}$ via~\eqref{eq:column-quotient}, we seek a generalized real Bott manifold $M$ with
\[
 D(\Phi_{k+1}[M])=\sum_{r=-1}^j z_r,\qquad
 z_j=\begin{cases}
 e_i\otimes z(T),&j=-1,\quad 1\le i\le k,\\[2pt]
 c(\sigma)\otimes z(T),&j=\dim\sigma\ge0.
 \end{cases}
\]

The facet labels that determine $z(T)$ give a Bott coloring of $P(T)$ upon projection to $G_k/\operatorname{span}\sigma$. In Section~\ref{subsection:5.2} we show how to read the fixed data of the restricted $G_k$-action on a generalized real Bott manifold from its $G_{k+1}$-valued Bott coloring.

In Section~\ref{subsection:5.3} we use these formulas to construct $M$ by adjoining simplex factors to $P(T)$. The original facet labels give $z(T)$, and we choose the new colors to supply the first tensor factor. Over each vertex of $P(T)$ we obtain $e_i$ from a fixed circle when $j=-1$ and $c(\sigma)$ from an isolated fixed point when $j\ge0$. We verify that all other fixed components contribute only to lower columns.

\subsection{Products of simplices and link cycles}\label{subsection:5.1}
The link $\LK(\sigma)$ is the independence complex of the vectors in $G_k\setminus\operatorname{span}\sigma$ projected to $G_k/\operatorname{span}\sigma$. Vectors with the same image retain their distinct labels in $G_k$. A set $T$ of vertices of the link is a maximal simplex precisely when $\sigma\cup T$ is a basis of $G_k$. For $t\in T$, a vertex $b\notin T$ can replace $t$ if $(T\setminus\{t\})\cup\{b\}$ is again a maximal simplex, equivalently if
\begin{equation}\label{eq:replacement}
 b\notin \operatorname{span}\bigl(\sigma\cup(T\setminus\{t\})\bigr).
\end{equation}
The hyperplane in~\eqref{eq:replacement} has $2^{k-1}$ vectors outside it, so $t$ has $2^{k-1}-1$ replacements. Hence for \mbox{$k\ge2$} no vertex lies in every maximal simplex, as required by Björner's theorem~\cite[\mbox{Theorem~7.8.4}]{Bjorner}.

Order the vectors $x=\sum_i x_i e_i$ lexicographically by $(x_k,\ldots,x_1)$, with $0<1$. Keep $T$ if every $t\in T$ has a replacement $b<t$. For $k=1$ and $\sigma=\emptyset$, the link is a point, so no $T$ is retained.

For each retained $T$, list the distinct least replacements as $b_1<\cdots<b_m$. Let $T_i$ consist of the $t\in T$ with least replacement $b_i$. Form the product of simplices
\begin{equation}\label{eq:product}
 P(T)=\prod_{i=1}^m\Delta^{|T_i|},\qquad
 \dim P(T)=|T|=k-|\sigma|=k-j-1.
\end{equation}
To describe the coloring of $P(T)$, recall that a \emph{characteristic function} on a simple polytope assigns colors in a $\Z$-vector space to its facets so that the colors at each vertex form a basis~\cite[Section~1]{DJ}.

Each facet of a product of simple polytopes is obtained by replacing one factor by a facet, whose color we retain. In $\Delta^2\times[0,1]$, for example, $F\times[0,1]$ has the color of the edge $F$, and $\Delta^2\times\{0\}$ has the color of the endpoint $0$.

Color the facets of the $i$th factor of $P(T)$ by the vectors in $T_i\cup\{b_i\}$ and identify each vertex of this factor with the color of its opposite facet. At a vertex $v=(v_1,\ldots,v_m)$ of $P(T)$, the colors of the incident facets, taken in $G_k$ before projection, form the set
\[
 S_v=\bigcup_{i=1}^m\bigl((T_i\cup\{b_i\})\setminus\{v_i\}\bigr).
\]

In the basis $\sigma\cup T$, the coefficient of $t$ in $b_i$ is $1$ exactly when $b_i$ can replace $t$, by~\eqref{eq:replacement}. This holds for $t\in T_i$ but fails for $t\in T_h$ with $h>i$, since $b_h>b_i$. Thus
\begin{equation}\label{eq:triangular}
 b_i\in\sum_{t\in T_i}t+\operatorname{span}\Bigl(\sigma\cup\bigcup_{h<i}T_h\Bigr).
\end{equation}
By~\eqref{eq:triangular}, the projected colors give a characteristic function of Bott type in $G_k/\operatorname{span}\sigma$ (see~\cite[Propositions~2.4--2.5 and (2.7)]{DU}, with the factors in reverse order). Thus $\sigma\cup S_v$ is a basis of $G_k$.

In this \emph{Bott coloring}, $T_i$ and $b_i$ project to the $i$th basis block and its additional color, respectively. We order the blocks so that each additional color is the sum of its basis colors plus a linear combination of colors in earlier blocks.

For $T\ne\emptyset$, the $S_v$ are the facets of Cordovil's sphere~\cite[Proposition~7.8.3]{Bjorner}, the join of the simplex boundaries on $T_i\cup\{b_i\}$. Their sum over $\Z$ is its fundamental cycle.

\begin{lemma}[Björner~{\cite[Theorem~7.8.4]{Bjorner}}]\label{lem:link-product}
The top reduced homology of $\LK(\sigma)$ has a basis represented by the cycles
\begin{equation}\label{eq:link-cycle}
 z(T)=\sum_{v\in\operatorname{Vert}(P(T))}[S_v]
\end{equation}
where $T$ ranges over all maximal simplices of the link for which every $t\in T$ has a smaller replacement. For $T=\emptyset$ we have $z(T)=[\emptyset]$.
\end{lemma}

\subsection{Generalized real Bott manifolds and \texorpdfstring{$G_k$}{Gk}-fixed data}\label{subsection:5.2}
Let $\lambda$ be a $G_{k+1}$-valued Bott coloring of $K=\prod_{i=1}^m\Delta^{n_i}$, where $\sum_i n_i=k+1$. The associated small cover is a generalized real Bott manifold~\cite[Remark~6.5]{CMS}. The quotient construction in~\cite[Remark~2.3 and Proposition~2.7]{DU} gives
\begin{equation}\label{eq:small-cover}
 M(K,\lambda)=\bigl(S^{n_1}\times\cdots\times S^{n_m}\bigr)/\ker\lambda,
 \qquad \lambda:\Z^{k+1+m}\longrightarrow G_{k+1}.
\end{equation}
Here $\lambda$ sends the coordinate vector $\mathbf e_F$ of each facet $F$ to its color $\lambda(F)$. Coordinate sign changes induce the standard $G_{k+1}$-action with orbit map $\pi:M(K,\lambda)\to K$ given by squaring the coordinates~\cite[Chapter~7]{BP}.

We restrict the action to $G_k$ via the standard inclusion
\[
 G_k\hookrightarrow G_{k+1}=G_k\times\Z,
 \qquad g\longmapsto(g,0).
\]
By the stabilizer formula~\cite[pp.~422--423]{DJ}, a point $x$ is fixed by $G_k$ precisely when
\[
 G_k\subseteq\operatorname{Stab}_{G_{k+1}}(x)
 =\operatorname{span}\{\lambda(F)\mid F\text{ is a facet of }K\text{ containing }\pi(x)\}.
\]
If $\pi(x)$ lies in the relative interior of an $r$-dimensional face, this span has rank $k+1-r$. Hence $x$ is fixed by $G_k$ exactly when $\pi(x)$ is a vertex or lies in the relative interior of an edge whose $k$ incident facet colors span $G_k$.

At a vertex $v$ of $K$, let $I(v)$ and $O(v)$ denote the sets of incident facet colors inside and outside $G_k$, respectively.

\begin{lemma}[Fixed data from the colors]\label{lem:colors}
Let $x$ be a $G_{k+1}$-fixed point and put $v_x=\pi(x)$.
\begin{enumerate}
\item[\textup{(i)}] If $|O(v_x)|\ge2$, then $x$ is an isolated $G_k$-fixed point. The unique nonzero relation among its tangent weights has length $|O(v_x)|$, and its tangent monomial $\tau_x$ satisfies
\begin{equation}\label{eq:point-color}
 \Dp(\tau_x)=c\bigl((O(v_x)+u)\setminus\{0\}\bigr)\otimes[I(v_x)]
 \qquad(u\in O(v_x)).
\end{equation}
\item[\textup{(ii)}] If $O(v_x)=\{u\}$, there is a unique edge $E$ through $v_x$ with incident colors $I(v_x)$. Its preimage $C=\pi^{-1}(E)$ is a $G_k$-fixed circle. Let $x'$ be the point over the other endpoint and write $O(v_{x'})=\{u'\}$. The normal weight basis is $B_C=I(v_x)^\vee=I(v_{x'})^\vee$. Viewing the monodromy $\epsilon_C$ in the $B_C$-summand of $\Cir$, we have
\begin{equation}\label{eq:circle-color}
 \epsilon_C=u+u',\qquad \Dc(\epsilon_C)=(u+u')\otimes[I(v_x)].
\end{equation}
\end{enumerate}
\end{lemma}
\begin{proof}
By Lü~\cite[pp.~290--291]{Lu3}, the $G_{k+1}$-weights at $x$ form the basis dual to the colors of the facets through $v_x$. Thus
\[
 T_xM(K,\lambda)\cong\bigoplus_{a\in I(v_x)\sqcup O(v_x)}\R_{\chi_a},
 \qquad \chi_a(b)=\delta_{ab}\quad(a,b\in I(v_x)\sqcup O(v_x)).
\]

Write $\bar\chi_a=\chi_a|_{G_k}$ and fix $u\in O(v_x)$. The basis of $G_k$ dual to $(\bar\chi_a)_{a\ne u}$ is
\[
 I(v_x)\sqcup\{b+u\mid b\in O(v_x)\setminus\{u\}\}.
\]
Since $\bar\chi_u$ vanishes on $I(v_x)$ and takes the value $1$ on each $b+u$, the unique nonzero relation among the restricted weights is
\[
 \sum_{a\in O(v_x)}\bar\chi_a=0.
\]

\textup{(i)} If $|O(v_x)|\ge2$, no $\bar\chi_a$ vanishes, so $x$ is isolated. Taking $\chi_0=\bar\chi_u$ gives $\sigma=(O(v_x)+u)\setminus\{0\}$ and $S=I(v_x)$ in~\eqref{eq:point-term}, proving~\eqref{eq:point-color}.

\textup{(ii)} If $O(v_x)=\{u\}$, then $\bar\chi_u=0$. Since $K$ is simple, the $k$ facets at $v_x$ colored by $I(v_x)$ meet in a unique edge $E$. As $I(v_x)$ spans $G_k$, we have $I(v_{x'})=I(v_x)$ and $C=\pi^{-1}(E)$ consists of two $G_k$-fixed arcs joining $x$ to $x'$. Thus the $\chi_u$-line is $T_xC$ and $B_C=I(v_x)^\vee$.

Since $u$ preserves $C=\pi^{-1}(E)$ and reverses $T_xC$, it interchanges the two arcs. At $x$, it fixes the normal fiber pointwise. For $\chi\in B_C$, choose a nowhere-zero section of the weight-$\chi$ normal line over one closed arc. Since $u$ commutes with $G_k$, it carries this section to one of the same weight over the other arc. The two sections agree at $x$. At $x'$, $u'$ fixes the normal fiber pointwise, so $u$ acts there as $u+u'\in G_k$. The transition sign at $x'$ is $(-1)^{\chi(u+u')}$. Hence
\[
 \chi(\epsilon_C)=\langle w_1(\xi_{C,\chi}),[C]_2\rangle=\chi(u+u')
 \qquad(\chi\in B_C).
\]
Thus $\epsilon_C=u+u'$, and~\eqref{eq:circle-duality} gives~\eqref{eq:circle-color}.
\end{proof}

\subsection{Construction of the geometric basis}\label{subsection:5.3}
Take $T$ as in Lemma~\ref{lem:link-product} and keep the original $G_k$-valued colors of $P(T)$. By~\eqref{eq:product} the simplex factors we add must have total dimension $k+1-\dim P(T)=j+2$. Fix $e\in G_{k+1}\setminus G_k$ and restrict the actions as in Section~\ref{subsection:5.2}.

For $j=-1$ and $1\le i\le k$, we lift $e_i\otimes z(T)$ by coloring the endpoints of $[0,1]$ with $e$ and $e+e_i$ to obtain monodromy $e_i$ in~\eqref{eq:circle-color}. Order the basis blocks as $T_1,\ldots,T_m,\{e\}$. The additional color $e+e_i$ differs from $e$ by a vector in the span of the preceding blocks, since $\operatorname{span}T=G_k$. This gives a Bott coloring $\lambda$. Set
\[
 R_{i,T}=M\bigl(P(T)\times[0,1],\lambda\bigr).
\]

For $j\ge0$, write $\sigma=\{\alpha_1,\ldots,\alpha_{j+1}\}$ in increasing order. We seek a $(j+2)$-dimensional product of simplices $K_{j+2}$ with a unique vertex $w_*$ incident to $j+2$ outside colors. To obtain $c(\sigma)\otimes[S_v]$ at $(w_*,v)$ from~\eqref{eq:point-color} with $u=e$, prescribe the colors at $w_*$ to be
\begin{equation}\label{eq:outside}
 A=e+(\{0\}\cup\sigma).
\end{equation}
These colors form a basis of $\langle e\rangle\oplus\operatorname{span}\sigma$. By Lemma~\ref{lem:colors}, fewer outside colors give contributions only in columns $r<j$.

\begin{lemma}[The additional factor]\label{lem:extra-factor}
For $\dim\sigma=j\ge0$, we can choose $K_{j+2}$ with a Bott coloring in $\operatorname{span}A$ whose colors at $w_*$ are precisely $A$. Every other vertex has $j+1$ outside colors for even $j$ and either $j+1$ or $j$ for odd $j$. For $j=0,1$, the inside colors on the facets of $K_{j+2}$ are precisely the elements of $\sigma$. The corresponding facets meet in an edge $E$ whose endpoints have outside colors $e$ and $e+\alpha_1$, respectively.
\end{lemma}
\begin{proof}
On a single simplex the additional color must be $\sum_{a\in A}a$, which lies in $G_k$ exactly for even $j$. We therefore use $\Delta^{j+2}$ for even $j$ and $\Delta^2\times\Delta^j$ for odd $j$.
\[
\renewcommand{\arraystretch}{1.25}
\begin{array}{c|c|c|c}
 j & \text{Factor} & \text{Basis colors at }w_* & \text{Additional color}\\ \hline
 \text{even} & \Delta^{j+2} & A & \sum_{i=1}^{j+1}\alpha_i\\ \hline
 \text{odd} & \Delta^2 & e,\ e+\alpha_1 & \alpha_1\\
 & \Delta^j & e+\alpha_2,\ldots,e+\alpha_{j+1} & \sum_{i=2}^{j+1}\alpha_i
\end{array}
\]
In the last row $\sum_{i=2}^{j+1}\alpha_i=e+\sum_{i=2}^{j+1}(e+\alpha_i)$ uses $e$ from the first block. The other additional colors are the sums of their respective basis blocks. This gives a Bott coloring.

Write $w=(w_h)$ and $w_*=(w_{*,h})$. In factor $h$, the facet opposite $w_{*,h}$ is the only one with an inside color. If $w_h\ne w_{*,h}$, then $w_h$ lies on this facet and misses exactly one facet with an outside color. Thus $w$ has $j+2-\#\{h\mid w_h\ne w_{*,h}\}$ outside colors.

For $j=0$, $E$ is the edge of $\Delta^2$ colored $\alpha_1$. For $j=1$, $E$ is the product of this edge with the endpoint of $\Delta^1$ colored $\alpha_2$. The other two edges of $\Delta^2$ give the stated outside colors.
\end{proof}

Since $\sigma\cup T$ is a basis of $G_k$, $A\cup T$ is a basis of $G_{k+1}$. On $K_{j+2}\times P(T)$, take the basis blocks of $A$ in the order given by the table in the proof of Lemma~\ref{lem:extra-factor}, followed by $T_1,\ldots,T_m$. Since $\operatorname{span}\sigma\subset\operatorname{span}A$, the terms from $\operatorname{span}\sigma$ in~\eqref{eq:triangular} use only earlier blocks. Thus the combined coloring $\lambda$ is of Bott type. Set
\[
 M_{\sigma,T}=M\bigl(K_{j+2}\times P(T),\lambda\bigr).
\]

\begin{proposition}\label{prop:basis-data}
\begin{enumerate}
\item[\textup{(i)}] The fixed set of $R_{i,T}$ consists of the circles over the edges $\{v\}\times[0,1]$ for $v\in\operatorname{Vert}(P(T))$. The corresponding cycle is
\[
 D(\Phi_{k+1}[R_{i,T}])=\Dc(\ell(R_{i,T}))=e_i\otimes z(T).
\]
\item[\textup{(ii)}] For $j=\dim\sigma\ge0$, we have
\[
 \bigl(D(\Phi_{k+1}[M_{\sigma,T}])\bigr)_r=
 \begin{cases}
  0,&r>j,\\
  c(\sigma)\otimes z(T),&r=j.
 \end{cases}
\]
\item[\textup{(iii)}] For $j=0,1$, the circle datum of $M_{\sigma,T}$ satisfies
\[
 \Dc(\ell(M_{\sigma,T}))=\alpha_1\otimes
 \sum_{v\in\operatorname{Vert}(P(T))}[S_v\cup\sigma]\ne0.
\]
For $j\ge2$, all fixed points of $M_{\sigma,T}$ are isolated, each with distinct tangent weights.
\end{enumerate}
\end{proposition}
\begin{proof}
\textup{(i)} At both endpoints of $\{v\}\times[0,1]$, the inside colors form $S_v$, which is a basis of $G_k$. By Lemma~\ref{lem:colors}\textup{(ii)}, the edge lifts to a fixed circle with monodromy $e+(e+e_i)=e_i$. Every vertex lies on such an edge. Summing~\eqref{eq:circle-color} over $v$ gives $e_i\otimes z(T)$ by~\eqref{eq:link-cycle}.

\textup{(ii)} At a vertex $(w,v)$ of $K_{j+2}\times P(T)$, all outside colors come from $K_{j+2}$. By Lemma~\ref{lem:extra-factor}, $|O(w,v)|\le j+2$, with equality precisely when $w=w_*$. An isolated fixed point over $(w,v)$ contributes to column $|O(w,v)|-2$ by Lemma~\ref{lem:colors}\textup{(i)}, while fixed circles contribute only to column $-1$. Hence no term occurs in a column $r>j$.

Let $x_v$ be the point over $(w_*,v)$. Here $O(w_*,v)=A$ and $I(w_*,v)=S_v$. Taking $u=e$ in~\eqref{eq:point-color} and using~\eqref{eq:outside}, we obtain
\[
 \Dp(\tau_{x_v})=c\bigl((A+e)\setminus\{0\}\bigr)\otimes[S_v]
 =c(\sigma)\otimes[S_v].
\]
Only the points $x_v$ contribute to column $j$. Summing over $v$ and using~\eqref{eq:link-cycle} gives
\[
 \bigl(D(\Phi_{k+1}[M_{\sigma,T}])\bigr)_j
 =\sum_v\Dp(\tau_{x_v})
 =c(\sigma)\otimes\sum_v[S_v]
 =c(\sigma)\otimes z(T).
\]

\textup{(iii)} Suppose $j=0,1$. By Lemma~\ref{lem:colors}, the point over a vertex $(w,v)$ lies on a fixed circle if and only if $|I(w,v)|=k$. The factor $P(T)$ contributes the $k-j-1$ colors in $S_v$. By Lemma~\ref{lem:extra-factor}, $K_{j+2}$ contributes the remaining $j+1$ inside colors precisely when $w$ is an endpoint of $E$, and these colors form $\sigma$.

Thus for each $v\in\operatorname{Vert}(P(T))$, the incident colors of $E\times\{v\}$ form the basis $S_v\cup\sigma$ of $G_k$. The fixed circles of $M_{\sigma,T}$ are exactly the preimages $C_v=\pi^{-1}(E\times\{v\})$. The outside colors at the two endpoints of $E\times\{v\}$ are $e$ and $e+\alpha_1$, so Lemma~\ref{lem:colors}\textup{(ii)} gives
\[
 B_{C_v}=(S_v\cup\sigma)^\vee,\qquad
 \epsilon_{C_v}=e+(e+\alpha_1)=\alpha_1.
\]
Summing~\eqref{eq:circle-color} over these circles gives
\[
 \Dc(\ell(M_{\sigma,T}))=\sum_v\epsilon_{C_v}\otimes[B_{C_v}^\vee]
 =\alpha_1\otimes\sum_v[S_v\cup\sigma].
\]
The sum is nonzero since the $S_v$ are distinct and disjoint from $\sigma$.

For $j\ge2$, Lemma~\ref{lem:extra-factor} gives at least $j+1$ outside colors for even $j$ and at least $j$ for odd $j$. In either case there are at least three. By Lemma~\ref{lem:colors}\textup{(i)}, all fixed points are isolated and no two weights coincide, since a repetition would give a relation of length two.
\end{proof}

\begin{theorem}[Geometric basis]\label{th:geometric-basis}
The following classes form a basis of $\E_{k+1}(G_k)$.
\begin{enumerate}
\item[\textup{(i)}] $[R_{i,T}]$ for $1\le i\le k$ and all bases $T$ of $G_k$ for which every $t\in T$ has a smaller replacement in $\X$.
\item[\textup{(ii)}] $[M_{\sigma,T}]$ for one representative $\sigma$ of each equivalence class of nonempty simplices in $\X$ and all maximal simplices $T$ of $\LK(\sigma)$ for which every $t\in T$ has a smaller replacement in that link.
\end{enumerate}
\end{theorem}
\begin{proof}
By~\eqref{eq:first-page} and Lemma~\ref{lem:link-product}, the homology classes of $e_i\otimes z(T)$ and $c(\sigma)\otimes z(T)$ form bases of the corresponding $E^1$-terms. By Proposition~\ref{prop:basis-data}, $[R_{i,T}]$ and $[M_{\sigma,T}]$ lift these classes via~\eqref{eq:column-quotient}. Induction on $j$ shows that the classes in columns $-1,\ldots,j$ form a basis of $F_j$. Each class lies in the image of~\eqref{equation:1.1} by construction, proving Theorem~\ref{th:C}.
\end{proof}

In particular, the $[R_{i,T}]$ form a basis of $F_{-1}=\{[M]\mid p(M)=0\}$. By Lemma~\ref{lem:replace-fixed}, $F_{-1}$ consists precisely of the classes admitting representatives with no isolated fixed points.

\begin{corollary}[Geometric basis for $\E_{k+1}^0(G_k)$]\label{cor:generators}
For $k\ge2$, the following classes form a basis.
\[
 [M_{\sigma,T}]\quad(\dim\sigma\ge2),\qquad
 [M\sqcup Q_{\ell(M)}]\quad(M\in\mathcal M).
\]
Here $\mathcal M$ is any subfamily of the manifolds in columns $-1,0,1$ of Theorem~\ref{th:geometric-basis} whose classes complete the $[Q_{B,\rho}]$ to a basis of $F_1$.
\end{corollary}
\begin{proof}
By~\eqref{equation:3.22}, the circle datum map $\ell:\E_{k+1}(G_k)\to\Cir$, $[M]\mapsto\ell(M)$, has kernel $\E_{k+1}^0(G_k)$ and section $a\mapsto[Q_a]$. The $[Q_{B,\rho}]$ form a basis of the image of this section by Lemma~\ref{lem:basic-bundle}. They lie in $F_1$ since each monomial in~\eqref{equation:3.15} has a weight relation of length two or three.

By the proof of Theorem~\ref{th:geometric-basis}, the classes in columns $-1,0,1$ form a basis of $F_1$, and the remaining classes span a complement to $F_1$. Thus we may choose $\mathcal M$ as stated.

The projection $[M]\mapsto[M\sqcup Q_{\ell(M)}]$ onto $\ker\ell$ fixes the first family by Proposition~\ref{prop:basis-data}\textup{(iii)} and sends the classes of $\mathcal M$ to a basis of $F_1\cap\ker\ell$. The fixed circles of $M\sqcup Q_{\ell(M)}$ can be removed by bordism as in the proof of Proposition~\ref{prop:reduction}.
\end{proof}
\par\endgroup

\subsubsection*{AI assistance}
The authors used ChatGPT (OpenAI) to assist with example construction, language editing, formatting, and reference checking. The authors take full responsibility for the content of the manuscript.

\setlength{\bigskipamount}{7pt plus 2pt minus 2pt}
\end{document}